\documentclass[10pt,reqno]{amsart}
\usepackage{amsmath,amssymb,amsthm}
\usepackage{geometry}
\usepackage[hidelinks]{hyperref}
\newtheorem{theorem}{Theorem}[section]
\newtheorem{localtheorem}{Theorem}

\newcommand{\C}{\mathbb C}
\newcommand{\R}{\mathbb R}
\newcommand{\supp}{\operatorname{supp}}
\numberwithin{equation}{section}
\allowdisplaybreaks[2]
\usepackage{microtype}
\usepackage{graphicx}
\usepackage{capt-of}
\hypersetup{pdfauthor={Gabriel P. Paternain},pdfsubject={Geodesic ray transforms of symmetric tensors}}
\newcommand{\cG}{\mathcal G}
\newcommand{\cA}{\mathcal A}

\hypersetup{pdftitle={Tensor tomography from two local theorems}}
\title[Tensor tomography from two local theorems]{Tensor tomography from two local theorems}
\author[G.~P. Paternain]{Gabriel P. Paternain}
\address{Department of Mathematics, University of Washington, Seattle, WA 98195, USA}
\email{gpp24@uw.edu}
\thanks{Work supported by the National Science Foundation
under Award No.~DMS-2347868. }
\date{}
\begin{document}
\raggedbottom
\begin{abstract}
We reduce solenoidal injectivity of the geodesic X-ray transform on
simple manifolds to two local results on the unit sphere bundle.
The argument works in every tensor rank and dimension $n\ge2$.
If the transport solution for a tensor in the kernel fails to have
a local tensor representation, we find an orbit of the geodesic flow such that this failure happens at exactly one point. The two local results exclude
such a point. We also prove solenoidal injectivity on
compact nontrapping surfaces with strictly convex boundary, even in the
presence of conjugate points, and local injectivity modulo potentials
near a strictly convex boundary point in every dimension $n\ge2$. I expect Theorems~A and~B (which come with Lean certificates) will have several other applications.
\end{abstract}
\maketitle

\section{Tensor tomography and the transport equation}\label{sec:strategy}

Let $(M,g)$ be a compact connected Riemannian manifold of dimension
$n\ge2$ with smooth strictly convex boundary. We call $M$ \emph{simple}
if it is nontrapping and no geodesic in $M$ has conjugate points,
including at its endpoints. All metrics and tensors are smooth
up to the boundary. We parametrize geodesics by arc length.

Write $\pi\colon SM\to M$ for the unit sphere bundle. Its fibre at $x$ is
$S_xM=\{v\in T_xM:|v|_g=1\}$, the unit sphere in $T_xM$.
Let $\varphi_t$ denote the geodesic flow and $X$ its generator.
Following the notation of
\cite[\S\S6.3--6.4]{GIP}, we associate to a symmetric covariant
$m$-tensor $f$ the function $\ell_m f(x,v)=f_x(v,\ldots,v)$ on $SM$,
with $\ell_0 f=f\circ\pi$. When $M$ is nontrapping, the geodesic X-ray transform is
\[
 I_m f(x,v)=I(\ell_m f)(x,v)
  =\int_0^{\tau(x,v)}\ell_m f(\varphi_t(x,v))\,dt,
  \qquad (x,v)\in\partial_+SM ,
\]
where $\partial_+SM$ consists of the inward-pointing unit vectors at
the boundary, including the set $\partial_0SM$ of tangent vectors.
If $v$ points strictly inwards, we integrate from $x\in\partial M$ until
the geodesic first returns to $\partial M$ at time $\tau(x,v)$. If $v$
is tangent, we set $\tau(x,v)=0$. Let $d^s$ denote the
symmetrized covariant derivative and $\delta^s$ its formal adjoint. In this note we prove:

\begin{theorem}\label{thm:result}
Let $M$ be simple. For every $m\ge1$ and every smooth symmetric
$m$-tensor $f$,
\[
 I_m f=0\quad\Longleftrightarrow\quad
 f=d^sa\quad\text{for some }a\in C^\infty(S^{m-1}T^*M)
                  \text{ with }a|_{\partial M}=0 .
\]
In particular, if $f$ is solenoidal, i.e.\ $\delta^s f=0$, then
$I_m f=0$ implies $f=0$. For functions, $I_0$ is injective.
\end{theorem}

Throughout, $a|_{\partial M}=0$ means that $a_x=0$ as a tensor on $T_xM$
for every $x\in\partial M$.

In their pioneering work, Pestov and Sharafutdinov
\cite[Theorem~2.2]{PeSh} proved solenoidal injectivity in all ranks
on simple manifolds of nonpositive sectional curvature. On simple surfaces Sharafutdinov
\cite{Sh} removed the curvature restriction in rank two, and Paternain,
Salo and Uhlmann \cite{PSU} treated all ranks. In dimensions $n\ge3$, Stefanov and Uhlmann \cite{SU}
proved the result for generic simple metrics in rank two, and
Ceki\'c and Lefeuvre \cite{CL} obtained generic injectivity in every rank.
The cases $m=0$ and $m=1$ are classical in every dimension.
See Mukhometov \cite{Mu} for functions and Anikonov and Romanov
\cite{AR} for one-forms. Thus the theorem is new for $m\ge2$ and $n\ge3$.

\subsection*{The transport equation}
Suppose $I_m f=0$. By \cite[Propositions~4.2.3--4.2.4]{GIP}
there is a smooth solution of
\[
                     Xu=\ell_m f,\qquad u|_{\partial SM}=0 .
\]
For $m\ge1$, integrating $X\ell_{m-1}a=\ell_m(d^sa)$ proves the reverse
implication. To prove the forward implication it suffices to show
$u=\ell_{m-1}a$. The equation and the boundary values then give
$f=d^sa$ and $a|_{\partial M}=0$ by fibrewise injectivity. For $m=0$
we seek to prove $u=0$.

\subsection*{Regular points}
\enlargethispage{1.5\baselineskip}
Conceptually, the proof rests on the new notion of \emph{regular point}. Near $p\in M$ use a
smooth orthonormal frame to identify each $S_xM$ with the unit sphere $S_pM$ at $p$.
For $m\ge1$ we call $(p,v_0)\in SM$ \emph{regular for $u$} if there
are open neighborhoods $U$ of $p$ in $M$ and $A$ of $v_0$ in $S_pM$, and
a smooth symmetric covariant $(m-1)$-tensor $a$ on $U$, such that
\[
               u(x,v)=\ell_{m-1}a(x,v)\qquad\text{on }U\times A .
\]
For $m=0$ regularity means that $u$ vanishes near $(p,v_0)$.
The definition is independent of the frame.

Write $\Sigma(u)$ for the set of nonregular points. The notion has
a microlocal flavour, as it singles out both a point and a direction.
Here the directions are velocities. For $m\ge1$ one has
\[
 \Sigma(u)=SM\cap\supp(\partial_v^m\widetilde u),\qquad
 \widetilde u(x,v)=|v|_g^{m-1}u(x,v/|v|_g),\quad v\ne0 .
\]
Indeed, near a regular point $\widetilde u$ is a homogeneous polynomial
in $v$ of degree $m-1$. Conversely, if its ordinary $m$th derivative in
$T_xM$ vanishes in a neighborhood, $\partial_v^{m-1}\widetilde u/(m-1)!$
is locally independent of $v$ and gives the tensor by Euler's identity.

An open set of directions determines a symmetric tensor by homogeneity
and polarization. Thus if every point is regular, the tensors glue.
Cover $S_pM$ by finitely many such open sets and shrink to a common
base neighborhood. The tensors agree on overlaps, so connectedness of
$S_pM$ gives a single tensor there. The same uniqueness applies as $p$ varies.

\subsection*{Two local results}
Let $M$ now be \emph{any} smooth Riemannian manifold of dimension $n\ge2$.
Suppose $Xu=\ell_m f$ near $(p,v_0)\in S(M^{\rm int})$, with $u,f$
smooth and real. Use the frame above and real analytic coordinates
on $S_pM$ centered at $v_0$.

\begin{localtheorem}[Holomorphic extension in the fibre variables]\label{thm:angular}
Suppose that for some $\varepsilon>0$ the point $\varphi_t(p,v_0)$
is regular whenever $0<|t|<\varepsilon$. Then $u$ extends to a jointly
smooth function on $U\times D$, holomorphic in the fibre variables,
where $U$ is a neighborhood of $p$ and $D\subset\C^{n-1}$ is a ball
centered at zero.
\end{localtheorem}

The same positive radius of analyticity in $v$ about $v_0$ works for
$u$ and all its base derivatives at every $x$ near $p$. Write
$A\subset S_pM$ for the neighborhood corresponding to $D\cap\R^{n-1}$.%
\footnote{The chosen orthonormal frame identifies $S_xM$ with $S_pM$, so we
view $A$ as a subset of $S_xM$ for each $x\in U$.}

\begin{localtheorem}[Continuation from one side]\label{thm:onepatch}
Suppose $u$ has the extension in Theorem~A. Let $s\colon U\to\R$
be smooth with
\[
                 s(p)=0,\qquad ds_p\ne0,\qquad ds_p(v_0)=0 .
\]
If for every $x\in U$ with $s(x)<0$ there is a direction $v\in A$
such that $(x,v)$ is regular, then $(p,v_0)$ is regular.
\end{localtheorem}

For each $x$ with $s(x)<0$, analyticity extends the tensor representation
(vanishing if $m=0$) from an open set of directions to all of $A$.
The regular direction may depend on $x$. Only tangency is required at $p$.
The second fundamental form of
$\{s=0\}$ is unrestricted. For $n=2$ Theorem~B is deduced from the
three-dimensional case on the product with an interval \cite[\S7]{TT}.

\subsection*{How the two results fit together}
What I find remarkable is that neither theorem requires any
assumption on $M$! The geometry enters in finding a point where both
apply. For the local problem a strictly convex boundary supplies such
a point directly (Section~\ref{sec:convexity}). On a simple manifold
one might try to proceed inwards along a convex foliation following the celebrated work of Uhlmann and Vasy in \cite{UV}. The examples
in \cite{Am} for every $n\ge3$ and in \cite{La} for $n=5$ show that
such a foliation need not exist. Naturally, these examples provide strong motivation to find a new approach for tensor tomography
in the simple case.

Expand a ball in the \emph{space of oriented geodesics} of a slightly larger
simple manifold until it first touches a geodesic whose lift contains a nonregular point.
Absence of conjugate points forces the first and last nonregular times
on this lift to coincide (Theorem~\ref{thm:rs-contact}). This gives the
orbit for Theorem~A. The same ball supplies the hypersurface for Theorem~B.

My aim in this note is to give complete geometric proofs of these
injectivity results, taking Theorems~A and~B as black boxes. For real analytic
metrics they play the role of the analytic regularity and the
Holmgren-type continuation behind the support theorems in \cite{MST}.
The point here is that analyticity in the fibre can replace analyticity
of the metric, because the geodesic spray is polynomial in the velocity.
The full proofs are in the companion
manuscript \cite[\S\S3--7]{TT}. Those with a technical disposition may wish to roll up their sleeves and attempt to prove Theorems A and B or dive into the details in \cite{TT}. For those who do not find that appealing the Lean certificate hopefully provides some comfort and frees them to use their time for other endeavours.

\section{An exterior ball in the space of oriented geodesics}\label{sec:rs-contact}

\subsection*{Boundary normalization}
Return to the solution $u$ of Section~\ref{sec:strategy}.
Choose a slightly larger simple manifold $M_1$ with $M\subset M_1^{\rm int}$
by \cite[Proposition~3.8.7]{GIP}. For $m\ge1$ let $\Pi$ be the fibrewise
orthogonal projection onto the range of $\ell_{m-1}$, namely the
direct sum of the spaces of spherical harmonics of degrees
$m-1,m-3,\ldots$ down to $0$ or $1$. Write
\[
    \Pi u=\ell_{m-1}a_0,\qquad w=u-\Pi u,\qquad F=f-d^sa_0 .
\]
For $m=0$ put $\Pi=0$, $w=u$ and $F=f$. Thus $Xw=\ell_m F$,
$w|_{\partial SM}=0$ and $\Pi w=0$. Also $a_0|_{\partial M}=0$ for $m\ge1$.

Let $r$ be inward distance to the boundary. In an orthonormal frame
$\Pi$ is fixed. Suppose the normal derivatives of $w$ through order $j$
vanish on the boundary, as they do for $j=0$. Differentiating the
equation $j$ times there gives $dr(v)\,\partial_r^{j+1}w=Q_m(v)$,
where $Q_m$ is a homogeneous polynomial of degree $m$ vanishing on
tangential vectors. For $m\ge1$ it is divisible by $dr$, so by continuity
$\partial_r^{j+1}w$ lies in the range of $\Pi$. It also lies in its
kernel, hence vanishes. For $m=0$ we have $Q_0=0$ and the same conclusion
follows. Thus $w$ and hence $F$ vanish to infinite order and extend
smoothly by zero \cite[Lemma~2.1]{TT}, even in the presence of conjugate points.

\subsection*{The compact set}
Keep the notation $w,F$ for these extensions. Thus
\begin{equation}\label{eq:rs-transport}
 w\in C^\infty(SM_1),\qquad Xw=\ell_m F,\qquad
 w=0\quad\text{over } M_1\setminus M .
\end{equation}
The following observation will let us move from an open set of directions
to a full fibre in the transport equation. If $m\ge1$ and
$w=\ell_{m-1}a$ on $U\times A$, applying $X$ gives
$\ell_m F=\ell_m(d^sa)$ there. Hence $F=d^sa$ on $U$ by uniqueness
in the fibre. It follows that
\[
          X(w-\ell_{m-1}a)=0 \quad\text{on }SM_1|_U
\]
in \emph{all} directions, even those outside $A$. If $m=0$, local
vanishing similarly gives $F=0$ on $U$ and $Xw=0$ over it.

Let $\Sigma=\Sigma(w)$ be the nonregular set of the extended
function in $SM_1$.
By definition regularity is open, so $\Sigma$ is closed. It is
contained in $SM$, hence compact in $S(M_1^{\rm int})$.
Let $\cG$ be the space of oriented geodesics in $M_1$ that start on
$\partial M_1$, enter $M_1^{\rm int}$ and end at their first return to
$\partial M_1$. Their initial vectors identify $\cG$ with
$\partial_+SM_1\setminus\partial_0SM_1$. Define
\[
 \kappa\colon S(M_1^{\rm int})\longrightarrow\cG,\qquad
 \kappa(x,v)=\text{the oriented geodesic through }(x,v).
\]
Exits are transverse by strict convexity. The implicit function
theorem gives smooth entry times, and the entry vector together
with time since entry gives local coordinates, with inverse given
by the flow. Thus $\kappa$ is a smooth submersion with
$\ker d\kappa=\R X$. The image $\cA=\kappa(\Sigma)$ is compact.
Thus $\cA$ records the geodesics along whose lifts the solution
fails somewhere to have a local tensor representation. 

\subsection*{First contact}
\begin{figure}[ht]
\centering
\includegraphics[width=\textwidth]{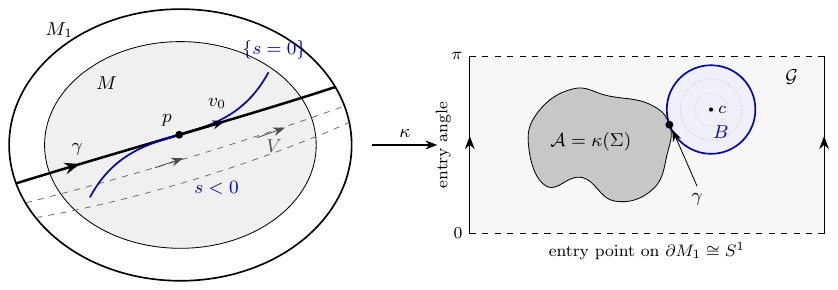}
\caption{First contact for $n=2$. The right panel shows
$\cA=\kappa(\Sigma)$ schematically near $\gamma$ in the space of
oriented geodesics $\cG\cong S^1\times(0,\pi)$. The ball $B$ expands about $c$
until it first touches $\cA$ at $\gamma$. Every geodesic in $B$ has an
entirely regular lift. On the left, the lift of $\gamma$ meets $\Sigma$
only at $(p,v_0)$. When $s(x)<0$ the geodesic through $(x,V(x))$ lies
in $B$ (dashed). No convexity of $\{s=0\}$ is needed.}
\label{fig:contact}
\end{figure}

The space $\cG$ is an open $(n-1)$-ball bundle over $\partial M_1$.
It is connected and noncompact since $M_1$ is simple and $n\ge2$
\cite[Proposition~3.8.5]{GIP}. If $\cA$ is nonempty it has a boundary
point. Take a coordinate chart $\chi$ about that point and choose
$c$ just outside the image of $\cA$ in the chart. Expand the Euclidean
ball about $c$ to the first radius $r$ at which its closure meets
that image. By choosing $c$ sufficiently close to the boundary point,
we keep the entire closed ball in the chart. Compactness there
ensures that the contact is attained, say at $\chi(\gamma)$. Set
\[
       B=\{\gamma':|\chi(\gamma')-c|<r\},\qquad
       \beta(\gamma')=r^2-|\chi(\gamma')-c|^2 .
\]
Here $\beta$ is a defining function for the boundary of the exterior
ball $B\subset\cG$ and is positive in $B$. No regularity of
$\partial\cA$ is required. See Figure~\ref{fig:contact}.

\begin{theorem}[An isolated contact]\label{thm:rs-contact}
Suppose $\Sigma\ne\varnothing$ and choose any such ball $B$ and point of contact
$\gamma$. At exactly one time $t_0$ the lift of $\gamma$
belongs to $\Sigma$. Write $(p,v_0)=(\gamma(t_0),\dot\gamma(t_0))$.
For each smooth unit vector field $V$ near $p$ with $V(p)=v_0$,
there is a smooth real function $s$ near $p$ such that
\begin{equation}\label{eq:rs-contact}
 s(p)=0,\qquad ds_p\ne0,\qquad ds_p(v_0)=0,\qquad
 s(x)<0\ \Longrightarrow\ (x,V(x))\text{ is regular for }w .
\end{equation}
\end{theorem}

\begin{proof}
\emph{The first and last nonregular times.}
Put $\lambda=d\beta_\gamma\ne0$ and $\psi=\beta\circ\kappa$ on the
preimage of the chart. Then
\[
 \zeta_t=(\gamma(t),\dot\gamma(t)),\qquad
 E_t=d\kappa_{\zeta_t}(\ker d\pi_{\zeta_t})\subset T_\gamma\cG,
 \qquad \pi\colon SM_1\to M_1
\]
describe the lifted geodesic and the images of its vertical spaces.
We have $\psi(\zeta_t)=0$ and $d\psi_{\zeta_t}\ne0$ along the interior
of $\gamma$. All points where $\psi>0$ are regular since
$B\cap\cA=\varnothing$.

The set of times for which $\zeta_t\in\Sigma$ is a nonempty compact
subset of the interior of the parameter interval. Let $t$ be its
minimum or maximum. We claim that
\[
                              \lambda|_{E_t}=0 .
\]
If this failed, we could tilt the direction at $\gamma(t)$ to obtain
a geodesic in $B$. The idea is to undo this tilt in a nearby fibre
where the direction of $\gamma$ is regular, then transport the resulting
tensor representation along the flow to $\zeta_t$.

Suppose then that $\lambda|_{E_t}\ne0$. Choose a vertical vector at
$\zeta_t$ on which $d\psi_{\zeta_t}$ is positive. Take a local product chart
with fibre coordinates $\theta$ and write
$\zeta_\tau=(x_\tau,\theta_\tau)$. Let $d$ be the coordinate
representation of this vertical vector. For all $\tau$ close enough to $t$,
\[
   \psi(x_\tau,\theta_\tau+rd)>0\qquad (0<r\le r_0)
\]
with some fixed $r_0>0$. Indeed, the starting value is zero and the
$r$-derivative stays positive by continuity.

For $m\ge1$, write $w=\ell_{m-1}a$ on a product neighborhood of the
far end $(x_t,\theta_t+r_0d)$. The same neighborhood contains the far
ends for nearby $\tau$. The observation following \eqref{eq:rs-transport}
gives $X(w-\ell_{m-1}a)=0$ in every direction over this base neighborhood.

Take $\tau$ just before the first nonregular time if $t$ is the
minimum, or just after the last if it is the maximum. The entire
closed segment in the fibre from $\zeta_\tau$ to $(x_\tau,\theta_\tau+r_0d)$
is regular. Cover it by a finite chain of overlapping product
neighborhoods. On every overlap, uniqueness on open sets of
directions identifies the two representing tensors over a neighborhood
of $x_\tau$. Following the chain back from its far end gives
$w=\ell_{m-1}a$ near $\zeta_\tau$. This neighborhood may shrink as
$\tau\to t$, but the base neighborhood on which $a$ is defined stays
fixed. For $\tau$ close to $t$ we can therefore flow the equality
for time $t-\tau$, shrinking the neighborhood of $\zeta_\tau$ so that
the trajectories stay over the domain of $a$.
Invariance gives $w=\ell_{m-1}a$ near $\zeta_t$,
a contradiction. For $m=0$ use $w=0$ at the far end, hence $F=0$
on the same base neighborhood, and transport the local vanishing
at $\zeta_\tau$ in exactly this way.

\emph{Where absence of conjugate points enters.}
A variation through unit-speed geodesics gives a Jacobi field
$J$ with $\langle D_tJ,\dot\gamma\rangle=0$. Its tangential component
is therefore a constant multiple of $\dot\gamma$. Quotienting by
time shifts identifies $T_\gamma\cG$ with the normal Jacobi fields
along $\gamma$. Indeed, prescribing the normal initial data
$(J(t),D_tJ(t))$ is equivalent to prescribing a variation of the
point and direction in $SM_1$ modulo $X$ by \cite[(3.7.3)]{GIP}.
Under this identification, varying the direction at the fixed
point $\gamma(t)$ gives precisely
\[
               E_t=\{J:J(t)=0\},\qquad \dim E_t=n-1 .
\]
If $t\ne t'$, absence of conjugate points in $M_1$ gives
$E_t\cap E_{t'}=\{0\}$. Thus
\[
                         E_t\oplus E_{t'}=T_\gamma\cG .
\]
The nonzero covector $\lambda$ cannot annihilate both spaces.
Consequently the first and last nonregular times coincide.

\begin{samepage}
\emph{The hypersurface in the base.}
At the unique nonregular point $(p,v_0)$ on the lift, $d\psi$ kills
$\ker d\pi$. Thus $d\psi_{(p,v_0)}=\pi^*\xi$ for some
$0\ne\xi\in T_p^*M_1$. Since $X\psi=0$, we have $\xi(v_0)=0$.
Given $V$ as in the statement, put
\[
                   s(x)=-\beta(\kappa(x,V(x))).
\]
The map $x\mapsto(x,V(x))$ is a section of $\pi$, so $s(p)=0$
and $ds_p=-\xi$. When $s(x)<0$ the geodesic through $(x,V(x))$
lies in $B$. This proves \eqref{eq:rs-contact}.\qedhere
\par\end{samepage}
\end{proof}

\subsection*{The global deduction}
\begin{proof}[Proof of Theorem~\ref{thm:result} from the two local results]
If $\Sigma$ is nonempty, choose $(p,v_0)$ as in
Theorem~\ref{thm:rs-contact}. Every other point on the lifted geodesic
is regular. Thus Theorem~\ref{thm:angular} gives a holomorphic extension
of $w$ in the fibre variables on $U\times D$. Choose a smooth unit
field $V$ through $v_0$ and take $s$ from \eqref{eq:rs-contact}.
Shrinking $U$ ensures $V(x)\in A$ for all $x\in U$. For $s(x)<0$ the point
$(x,V(x))$ is regular. Theorem~\ref{thm:onepatch} then gives
regularity at $(p,v_0)$, a contradiction.

Thus $\Sigma$ is empty. If $m=0$, regularity gives $u=w=0$ and
hence $f=0$. For $m\ge1$ the local tensors glue as in
Section~\ref{sec:strategy}, so $w=\Pi w=0$ on $SM$.
Then $u=\ell_{m-1}a_0$ gives $f=d^sa_0$ and $a_0|_{\partial M}=0$.
If $\delta^s f=0$, integration by parts gives
$\|f\|^2=(f,d^sa_0)=(\delta^s f,a_0)=0$.
\end{proof}

\subsection*{What Lean verifies}
Theorems~A and~B have separate Lean proofs in local Riemannian
coordinates for every $n\ge2$ and $m\ge0$ \cite[\S8]{TT}.
The proof of B takes the holomorphic extension as a hypothesis and
requires no regularity along the punctured orbit.

The global certificate covers Theorem~\ref{thm:result} in ball
coordinates for smooth tensors of every rank in dimensions $n\ge3$.
The reduction to ball coordinates \cite[Proposition~3.8.5]{GIP},
the global surface case and the results of
Section~\ref{sec:convexity} lie outside the formalization.

\section{Strict convexity and nontrapping surfaces}\label{sec:convexity}

In Section~\ref{sec:rs-contact} we found a point of first contact in the space of
oriented geodesics. A strictly convex function lets us do this directly on $M$.

\begin{theorem}[Global injectivity]\label{thm:convex}
Let $M$ be compact, $\dim M\ge2$, with strictly convex boundary.
The conclusion of Theorem~\ref{thm:result} holds if $M$ admits a smooth
strictly convex function, i.e.\ one whose Hessian is positive definite
up to the boundary. This includes compact nontrapping surfaces with
strictly convex boundary, even with conjugate points.
\end{theorem}

\begin{proof}
Let $\psi$ be such a function. By compactness $\nabla^2\psi\ge cg$
for some $c>0$. Thus $(\psi\circ\gamma)''\ge c$ along unit-speed geodesics,
so $M$ is nontrapping. Given $I_m f=0$, solve the transport equation
and form $w,F$ as in Sections~\ref{sec:strategy} and~\ref{sec:rs-contact}.
Extend the metric and $\psi$ across $\partial M$, decreasing $c$ if necessary.
The smooth zero extensions of $w,F$ still satisfy $Xw=\ell_m F$ and $\Pi w=0$.

\smallskip
\noindent
\begin{minipage}{.60\linewidth}
\setlength{\parindent}{1em}\noindent
If $w\ne0$, let $p$ maximize $\psi$ on $K=\pi(\supp w)$.
As the closure of the open set $\pi(\{w\ne0\})$, $K$ has no isolated
points. Hence $d\psi_p\ne0$, for otherwise $p$ would be a strict
local minimum. Put $s=\psi(p)-\psi$ and $H=\{s=0\}$. We have $w=0$
over $\{s<0\}$ and hence over $H$ near $p$.

Take a unit vector $v_0$ tangent to $H$ at $p$.
The corresponding geodesic satisfies $s(\gamma(t))\le-ct^2/2$ for
small $|t|$. Thus $w$ vanishes near the punctured orbit.
Theorem~A gives the angular extension and Theorem~B gives
regularity at $(p,v_0)$.
\end{minipage}\hfill
\begin{minipage}{.37\linewidth}
\centering
\includegraphics[width=\linewidth]{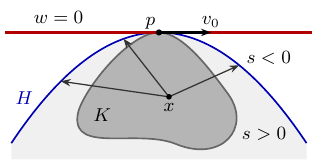}
\captionindent=0pt
\abovecaptionskip=4pt
\captionof{figure}{The tangent geodesic at $p$ and three geodesics
from $x$ to $H$.}
\label{fig:convex}
\end{minipage}\par\medskip
For $m\ge1$ we obtain $w=\ell_{m-1}b$ on a product neighborhood.
Since $w=0$ over $\{s<0\}$, uniqueness on an open set of directions
gives $b=0$ there and hence on $H$ by continuity.
As in Section~\ref{sec:rs-contact}, $X(w-\ell_{m-1}b)=0$
in \emph{all} directions near $p$. For $m=0$ we get $Xw=0$.

Now take $x$ near $p$ with $s(x)>0$ (Figure~\ref{fig:convex}).
For any unit-speed geodesic $\gamma$ with $\gamma(0)=x$, choose
$\varepsilon=\pm1$ so that $\varepsilon(s\circ\gamma)'(0)\le0$.
Then $s(\gamma(\varepsilon t))\le s(x)-ct^2/2$ for small $t\ge0$.
Thus we reach $H$ within time $\sqrt{2s(x)/c}$, uniformly in the
direction, and hence within our neighborhood for $x$ close enough to $p$. Transporting back from $H$ gives
$w=\ell_{m-1}b$ on the whole fibre (or $w=0$ for functions).
Thus $w=\Pi w=0$ near $p$, contradicting $p\in K$.
We conclude as in Section~\ref{sec:rs-contact}.

On compact nontrapping surfaces with strictly convex boundary,
the existence of $\psi$ is due to Betel\'u, Gulliver and Littman
\cite{BGL} (see \cite[Lemma~2.2]{PSUZ}).
\end{proof}

\subsection*{The local problem}
The global proof is considerably simpler than the local one because
we already have a transport solution $w$ on all of $SM$ with $\Pi w=0$.
Locally the geodesics joining boundary points may cover only a patch
of directions, so we cannot use the projection $\Pi$. For $m\ge1$ we shall fix the potential
by the more elaborate construction of transverse geodesic fields $V_i$.

\begin{theorem}[Local injectivity]\label{thm:local}
Fix an integer $m\ge0$. Let $p$ be a strictly convex boundary point of a Riemannian manifold
$M$ of dimension $n\ge2$ and $O$ a relative neighborhood of $p$. There
is a neighborhood $O'\subset O$ of $p$ with the following property.
Suppose a smooth symmetric $m$-tensor $f$ on $O$ integrates to zero
along every geodesic $\gamma\colon[0,L]\to O$ with
$\gamma(0),\gamma(L)\in\partial M$ and $\gamma((0,L))\subset M^{\rm int}$.
For $m=0$ we have $f=0$ on $O'$.
For $m\ge1$ we have $f=d^sa$ on $O'$ for a smooth symmetric $(m-1)$-tensor
$a$ vanishing on $O'\cap\partial M$.
\end{theorem}

For $n\ge3$ Uhlmann and Vasy \cite{UV} proved stable local inversion
for functions by the scattering calculus. For ranks one and two see
\cite{SUV} and for rank four see \cite{dHUZ}. Here we prove uniqueness
for smooth data, with $O'$ independent of $f$.

\begin{figure}[!ht]
\centering
\begin{minipage}{.655\textwidth}
\includegraphics[width=\linewidth]{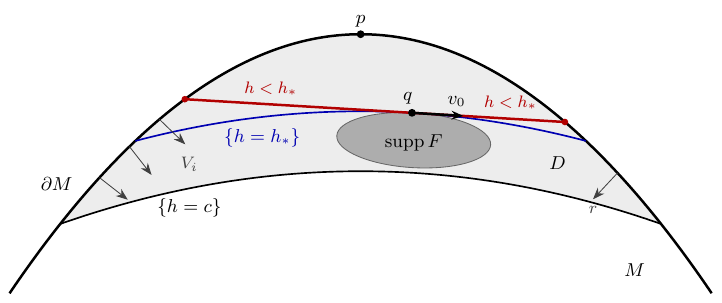}
\end{minipage}\hfill
\begin{minipage}{.32\textwidth}
\captionindent=0pt
\caption{Theorem~\ref{thm:local}. In the cap $D=\{r\ge0,\ h\le c\}$
the levels of $h$ first meet $\supp F$ at $q$. In the case shown,
$q$ lies in the interior of $M$. The tangent geodesic reaches
$\partial M$ in both directions and misses $\supp F$ away from $q$.
The fields $V_i$ fix the potential.}
\label{fig:cap}
\end{minipage}
\end{figure}

\begin{proof}
Extend the metric across $\partial M$ near $p$. Work in an open
neighborhood $W$ of $p$ in this extension, with $W\cap M\subset O$.
Let $r$ be signed distance to $\partial M$, positive inside $M$.
For $m=0$ put $F=f$ and go directly to the zero extension below.

\emph{Fixing the potential.}
For $m\ge1$ put $N=\dim S^{m-1}T_p^*M$. Choose $N$ strictly inward
unit vectors at $p$ whose evaluations form a basis of $(S^{m-1}T_p^*M)^*$.
This is possible since an open set of directions determines a tensor.
Extend them as smooth inward unit fields $v_i$ along $\partial M$ and put
\[
  \gamma_{i,y}(t)=\exp_y(t v_i(y)),\qquad
  V_i(\gamma_{i,y}(t))=\dot\gamma_{i,y}(t).
\]
Each map $(y,t)\mapsto\gamma_{i,y}(t)$ gives coordinates near $p$,
since its differential $(Y,\dot t)\mapsto Y+\dot t\,v_i(p)$ at $(p,0)$ is invertible
by transversality. Thus $V_i$ is smooth on a smaller $W$ and
$\nabla_{V_i}V_i=0$.

For $y\in\partial M$ near $p$, integrate from the boundary by setting
\[
 a_i(\gamma_{i,y}(t))=\int_0^t
       \ell_m f(\gamma_{i,y}(s),\dot\gamma_{i,y}(s))\,ds,\qquad t\ge0.
\]
Shrink $W$ so that $\gamma_{i,y}$ stays in $O$ from $y$ to $x=\gamma_{i,y}(t)$. The $N$ numbers
$a_i(x)$ determine a single tensor $a(x)$. For instance, when $m=2$,
$a(x)$ is the one-form taking the value $a_i(x)$ on each basis vector
$V_i(x)$. In general, the evaluation map
\[
 E_x\colon S^{m-1}T_x^*W\longrightarrow\R^N,\qquad
 E_x b=\big(\ell_{m-1}b(x,V_i(x))\big)_{i=1}^N
\]
is invertible at $p$ and hence throughout a smaller $W$. Thus
$a(x)=E_x^{-1}(a_1(x),\ldots,a_N(x))$ is smooth and vanishes on
$\partial M$. Since $\nabla_{V_i}V_i=0$,
\[
 \ell_m(d^sa)(x,V_i(x))=V_i a_i(x)=\ell_m f(x,V_i(x)).
\]
Hence $F=f-d^sa$ satisfies $\ell_m F(x,V_i(x))=0$ for every $i$.
For each geodesic in $W$ with endpoints on $\partial M$ and interior
in $M^{\rm int}$, the integral of $\ell_m F$ is still zero since $a$
vanishes at both endpoints.

\emph{Zero extension.}
Write $F=r^jF_j$, initially with $j=0$. At $x\in W\cap\partial M$ tilt a
unit tangent $v$ slightly inwards and follow the geodesic $\gamma$ from
$x$ to its first return to $\partial M$. By strict convexity these
geodesics shrink to $x$ with velocities tending to $v$. Dividing the
vanishing integral of $r^j\ell_m F_j$ by $\int_\gamma r^j\,dt>0$ and
passing to the limit gives $\ell_m F_j(x,v)=0$. For $m=0$ this gives
$F_j=0$ at the boundary. For $m\ge1$ the homogeneous polynomial
of $F_j$ at a boundary point $x$ is divisible by $dr_x$, so
\[
 \ell_m F_j(x,v)=dr_x(v)\,\ell_{m-1}b(x,v)
 \quad\text{for some } b\in S^{m-1}T_x^*W .
\]
In the interior $\ell_m F_j(x,V_i(x))=0$ since $r>0$. By continuity
this holds at the boundary as well. Since $dr(V_i)>0$, we obtain
$E_x b=0$, hence $b=0$ by invertibility.
Thus $F_j$ vanishes at the boundary in every rank. Dividing by $r$
completes the induction, so $F$ extends smoothly by zero to $W$.

\emph{A neighborhood independent of $f$.}
In boundary normal coordinates $(r,y)$ centered at $p$, put
$h=r-r^2+\delta|y|^2$. For small $\delta>0$ the Hessian of $h$ is
negative definite near $p$, since $\nabla^2r$ is negative on tangents
and kills the normal at $p$. Shrink $W$ so that $dh\ne0$,
$\nabla^2h\le-\kappa g$ for some $\kappa>0$ and, for $m\ge1$,
$V_i h>0$ for every $i$, since $dh_p=dr_p$.
Since $h\ge r/2+\delta|y|^2$ for small $r\ge0$, the cap
$D=\{r\ge0,\ h\le c\}$ shrinks to $p$ as $c\downarrow0$. Choose $c>0$
so small that $D\subset O$ is compact and every unit-speed geodesic
starting in $D$ stays in $W$ for $|t|\le T=2\sqrt{c/\kappa}$.
We claim $F=0$ on $O'=D\cap\{h<c\}$. See Figure~\ref{fig:cap}.

Otherwise minimize $h$ on $D\cap\supp F$ at $q$, with $h(q)=h_*<c$.
The point $q$ may lie on $\partial M$. Take a unit vector $v_0$ tangent
to this level at $q$. The corresponding geodesic satisfies
\[
 h(\gamma(t))\le h_*-\kappa t^2/2\quad (|t|\le T),\qquad
 h(\gamma(\pm T))\le h_*-2c<0 .
\]
\emph{A local transport solution.}
For $z$ near $(q,v_0)$ in $SW$, put $\gamma_z(t)=\pi\varphi_t z$.
By continuous dependence on the compact interval $[-T,T]$ and the
strict inequalities above, $\gamma_z$ stays in $W\cap\{h<c\}$ and
$h(\gamma_z(\pm T))<0$. Both endpoints thus lie outside $M$.
Each time $\gamma_z$ enters $M^{\rm int}$, it stays in $D$ from entry
to exit, with both endpoints on $\partial M$. The integral over each
such interval is zero, and $F$ vanishes elsewhere. Hence
\[
 u(z):=\int_{-T}^0\ell_m F(\varphi_t z)\,dt
       =-\int_0^T\ell_m F(\varphi_t z)\,dt .
\]
This defines a smooth function with
$Xu(z)=\ell_m F(z)-\ell_m F(\varphi_{-T}z)=\ell_m F(z)$.
If $h(\gamma_z(0))<h_*$, concavity gives $h\circ\gamma_z<h_*$
on at least one of $[-T,0]$ and $[0,T]$. On that half, $F$ vanishes
by minimality of $h_*$ and the zero extension. Thus $u=0$ where
$h\circ\pi<h_*$, in particular near $\varphi_t(q,v_0)$ for all
sufficiently small $t\ne0$.

Theorem~A gives the angular extension at $(q,v_0)$ and Theorem~B
with $s=h-h_*$ gives regularity there. For functions this gives $F=0$
near $q$. For $m\ge1$ we obtain $u=\ell_{m-1}b$ on a product
neighborhood. As in Section~\ref{sec:rs-contact}, uniqueness on an
open set of directions gives $F=d^sb$ on its base and $b=0$ where
$h<h_*$. The identity $F=d^sb$ holds in every direction, including the
$V_i$, which may lie outside the angular patch. Thus
\[
 b_i(x):=\ell_{m-1}b(x,V_i(x)),\qquad
 V_i b_i(x)=\ell_m F(x,V_i(x))=0 .
\]
Since $V_i h>0$, following each $V_i$ backwards from points sufficiently
close to $q$ takes us into $\{h<h_*\}$ within the base neighborhood.
Thus every component of $E_x b(x)$ vanishes near $q$. Invertibility
gives $b=0$ and hence $F=0$ there. In both cases we contradict $q\in\supp F$.
\end{proof}

\subsection*{Remark (from local to global)}
Theorem~\ref{thm:convex} also follows from Theorem~\ref{thm:local}.
Take $p,s,H$ as in the first proof. Work in the extended manifold,
so even when $p\in\partial M$ the set $\{s\ge0\}$ has strictly convex
boundary $H$ near $p$. Since $w$ vanishes over $H$, $\ell_m F=Xw$
integrates to zero along every geodesic near $p$ with both endpoints
on $H$ and interior in $\{s>0\}$.
Theorem~\ref{thm:local} gives $F=d^sb$ on this side near $p$, with
$b|_H=0$ (or $F=0$ for functions). Transporting back from $H$ as before gives the same contradiction.

For functions on surfaces these results answer Open Problems~1 and~5
of \cite[\S15.1]{GIP}. In the real analytic category, the case of functions was proved in \cite{MST}.

\subsection*{An open problem}
Let $M$ be a closed connected manifold with Anosov geodesic flow and dimension $\geq 3$.
If a smooth symmetric $2$-tensor $f$ integrates to zero over every
closed geodesic, \emph{must $f=d^sa$ for some smooth one-form $a$?}
This holds for generic Anosov metrics \cite[Theorem~1.1]{CL}.

By the smooth Liv\v{s}ic theorem there is a smooth
solution of $Xu=\ell_2 f$. Its odd part in $v$ is again a solution.
Transitivity makes this odd solution $u$ unique. In particular, if
$f=d^sa$, then $u=\ell_1 a$. Thus the question is precisely whether
$\Sigma(u)$ is empty.

Theorems~A and~B still apply locally. What we have lost is a starting point.
In Section~\ref{sec:rs-contact}, each geodesic in $\cG$ starts and ends on
$\partial M_1$, so $w$ vanishes near both ends of its lift. A periodic return
gives only an equality of values. Moreover, if $\Sigma(u)\ne\varnothing$,
the characterization in Section~\ref{sec:strategy} shows that
$\partial_v^2\widetilde u$ is nonzero on a nonempty open subset of
$SM$. Every dense orbit meets this set. Thus no open family of
entirely regular geodesics is available to start the argument of
Section~\ref{sec:rs-contact}. I would love to know the answer to this problem.

\newpage
\section{Remarks}\label{sec:remarks}

\subsection*{Use of AI}
And now the inevitable statement of modern times: I used OpenAI's ChatGPT and Codex extensively to develop and test
arguments, search the literature and draft both manuscripts. Codex
wrote the Lean code and ran the checks. I compared the formal statements
in Lean with their mathematical formulations. I directed the work and take
responsibility for the mathematics, the text and the pains inflicted by my sense of humor.

\subsection*{Final thoughts}
I have no plans to submit this note to a journal. What would be the
point? I wanted to rid myself of the daily irritation of not knowing
whether one could solve tensor tomography on simple manifolds.
(I am now free to find new sources of irritation.) The other motive was sheer curiosity.
I wanted to see how far the current AI models could go and to
experience a Lean formalization from beginning to end.

I confess I have not dived in detail into the proofs of Theorems A and B. Instead I have probed their validity by exploring different extensions with an eye towards different applications (much more fun). In some cases my intuition was confirmed and in others I was found in a blatant mathematical ``offside''. You do not need a Lean certificate to believe that I have tried magnetic flows and the non-abelian X-ray transform, but I will refrain from telling you about the outcomes so you can explore them on your own.

But why do it at all? Long ago I asked my father why I had to study
something apparently useless. His answer was a variation on a remark
of Aristippus of Cyrene
(\href{https://fgh.perseids.org/read/greekLit/tlg0004/tlg001/perseus-eng2/2.8.68-2.8.77}{Diogenes La\"ertius, II.72}). ``If for no other reason, at least so
that when you go to the theatre you will not sit there like a stone
upon a stone.'' I suspect my father substituted the Greek theatre for the Estadio Centenario.

\end{document}